\documentclass[12pt,oneside]{amsart}

\usepackage{fullpage}
\usepackage{amssymb}
\usepackage{mathrsfs}
\usepackage[all]{xy}
\usepackage{enumerate}
\usepackage{amsthm}
\usepackage{psfrag}
\usepackage{ifthen}
\usepackage{comment}
\usepackage{caption}
\usepackage{todonotes}
\usepackage{algorithm}
\usepackage{algpseudocode}
\usepackage{graphicx}

\usepackage{tikz}
\usetikzlibrary{cd}

\newtheorem{theorem}{Theorem}[section]
\newtheorem{lemma}[theorem]{Lemma}
\newtheorem{metalemma}[theorem]{Meta Lemma}
\newtheorem{proposition}[theorem]{Proposition}
\newtheorem{corollary}[theorem]{Corollary}

\usepackage{hyperref}

\theoremstyle{definition}
\newtheorem{definition}[theorem]{Definition}

\newtheorem{example}[theorem]{Example}

\newtheorem*{theorem**}{Theorem\theoremnum}
\newenvironment{theorem*}[1][]{%
  \edef\theoremnum{\if\relax\detokenize{#1}\relax\else~#1\fi}
  \begin{theorem**}
}{%
  \end{theorem**}
}  

\newtheoremstyle{case}{}{}{}{}{}{:}{ }{}
\theoremstyle{case}

\newcommand{\bel}[1]{\begin{equation}\label{#1}}
\newcommand{\ee}{\end{equation}}

\newcommand{\LBA}{\left\{\begin{array}}
\newcommand{\EAR}{\end{array}\right.}

\def\NP{{\mathbf{NP}}}

\makeatletter
\def\blfootnote{\xdef\@thefnmark{}\@footnotetext}
\makeatother

\newcommand{\gp}[1]{{\left\langle #1 \right\rangle}}
\newcommand{\gpr}[2]{{\left\langle #1 \mid #2 \right\rangle}}

\newcommand{\Set}[2]{\left\{\, #1 \;\middle|\; #2 \,\right\}}

\DeclareMathOperator{\Aut}{{Aut}}

\title{A Geometric Approach to the Complexity of Spherical Equations over Right-Angled Artin Groups}
\author{Hanwen Shen}
\address{Department of Mathematical Sciences,
Stevens Institute of Technology,
Hoboken, NJ 07030}
\email{hshen13@stevens.edu}

\author{Alexander Ushakov}
\address{Department of Mathematical Sciences,
Stevens Institute of Technology,
Hoboken, NJ 07030}
\email{aushakov@stevens.edu}
\author{Yankun Wang}
\address{School of Mathematics and Statistics,
Qingdao University,
308 Ningxia Road,
Qingdao, Shandong 266071, P. R. China}
\email{yankun3456@gmail.com}

\begin{document}

\begin{abstract}
We investigate the computational complexity of quadratic
equations over partially commutative groups (right-angled
Artin groups).
We establish a complete complexity classification of the
Diophantine problem for spherical equations over finitely
generated partially commutative groups: the problem is
solvable in linear time in the abelian case and is
NP-complete in the nonabelian case.
Furthermore, we prove that the uniform version of the
problem, in which the defining graph of the group is
part of the input, is NP-complete.
Our approach is based on a geometric characterization
of solvability of quadratic equations in terms of systems
of labeled, cooriented arcs on compact surfaces.
In the spherical case, this characterization yields
a polynomial-time reduction to the weak realizability
problem for graphs in the plane, thereby establishing
NP-membership without requiring polynomial bounds on
the lengths of solutions or the areas of solution diagrams.
\end{abstract}



\maketitle

\section{Introduction}
\label{se:Introduction}

\subsection{Partially commutative groups}
\label{se:pc-groups}

Let $\Gamma=(X,E)$ be a finite simplicial graph.
The \emph{partially commutative group}, also known as
the \emph{right-angled Artin group} (RAAG), associated
with $\Gamma$ is the group
\[
G_\Gamma=
\langle X\mid [x,y]=1,\ \{x,y\}\in E\rangle.
\]
Partially commutative groups form a natural class
interpolating between free groups and free abelian groups,
which correspond to edgeless and complete graphs,
respectively.

The early development of the theory of partially
commutative groups is due to Baudisch~\cite{Baudisch1981}
and Droms~\cite{Droms1987,Droms1987Iso,Droms1987Subgroups},
the latter studying these groups under the name
\emph{graph groups}.
Many algebraic, geometric, and computational properties
of partially commutative groups are governed by the
combinatorial structure of their defining graphs.
This interplay between algebra and combinatorics makes
partially commutative groups a natural setting for the
study of algorithmic problems.

Several fundamental algorithmic problems over finitely
generated partially commutative groups admit efficient
solutions.
For a fixed defining graph, the word problem is solvable
in linear time~\cite{LiuWrathallZeger1990}, as is the
conjugacy problem~\cite{CrispGodelleWiest2009}.
Furthermore, Droms~\cite{Droms1987Iso} proved that two
finitely generated partially commutative groups are
isomorphic if and only if their defining graphs are
isomorphic.
Consequently, the isomorphism problem for these groups,
given by their defining graphs, is computationally
equivalent to the graph isomorphism problem and hence
admits a quasipolynomial-time algorithm
\cite{Babai2015GraphIso}.

\subsection{Equations over partially commutative groups}
\label{se:equations-over-raag}

The study of equations over groups is a central topic
in combinatorial group theory and algorithmic algebra.
Baumslag, Myasnikov, and Remeslennikov
\cite{BaumslagMyasnikovRemeslennikov1999}
developed the foundations of algebraic geometry over
groups, introducing a framework for studying algebraic
sets through their associated coordinate groups.
For free groups, the work of Kharlampovich and Myasnikov
\cite{KharlampovichMyasnikov2006} established deep
connections between solution sets of equations and
algebraic decompositions of coordinate groups.
Several aspects of this theory have subsequently been
developed for partially commutative groups
\cite{CasalsRuizKazachkov2011,
CasalsRuizDuncanKazachkov2023}.

From an algorithmic perspective, a fundamental question
is whether a given equation or system of equations
over a group admits a solution.
Diekert and Muscholl~\cite{DiekertMuscholl2006}
established the decidability of the existential theory
of free partially commutative monoids with involution
and, as a consequence, the decidability of equations
over partially commutative groups.
Automata-theoretic methods have also been used to obtain
formal-language descriptions of solution sets of
equations~\cite{CiobanuDiekertElder2015}.
In a different direction, Casals-Ruiz and Kazachkov
\cite{CasalsRuizKazachkov2011} developed an analogue
of Makanin--Razborov diagrams for systems of equations
over partially commutative groups.

Although these results establish decidability and
provide structural descriptions of solution sets,
they do not directly yield sharp complexity bounds
for restricted classes of equations.
In this paper, we investigate the computational
complexity of quadratic equations over partially
commutative groups, concentrating on the spherical case.

\subsection{Quadratic equations}
\label{se:quadratic-equations}

Let $G$ be a group, let $Z$ be a finite set of variables,
and let $F(Z)$ be the free group with basis $Z$.
An \emph{equation over $G$} is an expression
\[
W=1,
\]
where $W$ is a word over the alphabet
$Z^{\pm1}\sqcup G$.
The word $W$ determines an element of the free product
$F(Z)*G$.
The elements of $G$ occurring in $W$ are called
the \emph{coefficients} of the equation.

A \emph{solution} of the equation $W=1$ over $G$
is a homomorphism
\[
\varphi\colon F(Z)*G\longrightarrow G
\]
such that
\[
\varphi|_G=\operatorname{id}_G
\qquad\text{and}\qquad
\varphi(W)=1.
\]
Equivalently, a solution is an assignment of elements
of $G$ to the variables under which the equation
becomes an equality in $G$.

\begin{definition}
An equation $W=1$ over $G$ is called \emph{quadratic}
if every variable occurring in the word $W$ occurs
exactly twice, counting occurrences of the variable
and its inverse.
\end{definition}

Quadratic equations occupy a prominent place in the
theory of equations over groups owing to their
connections with the topology of compact surfaces
and the theory of automorphisms of free groups.
Their study over free groups goes back to
Malcev~\cite{Malcev1962}.
Subsequent developments include the algebraic approach
of Comerford and Edmunds~\cite{ComerfordEdmunds1989}
and the geometric approaches of Culler~\cite{Culler1981}
and Olshanskii~\cite{Olshanskii1990}.
Decidability of quadratic equations over free groups
was established by Comerford and Edmunds~\cite{Comerford1981}.
Later, Kharlampovich, Lysenok, Myasnikov, and Touikan
\cite{Kharlampovich2010} proved that the Diophantine
problem for quadratic equations over any nonabelian
finitely generated free group is $\NP$-complete,
with $\NP$-hardness holding even for spherical equations.

Beyond free groups, quadratic equations have been
studied over various classes of finitely generated
groups.
The Diophantine problem for quadratic equations is
$\NP$-complete over every fixed noncyclic torsion-free
hyperbolic group~\cite{KMTV} and decidable over the
first Grigorchuk group~\cite{LMU2016}.
Over free metabelian groups, the problem is
$\NP$-complete for spherical equations~\cite{LU2016}
and, more generally, for orientable quadratic
equations~\cite{LU2021}.
$\NP$-completeness was also established for quadratic
equations over metabelian Baumslag--Solitar groups
\cite{MU2023} and the lamplighter group~\cite{UW2025}.
More general complexity results for orientable
quadratic equations over wreath products of finitely
generated abelian groups were obtained in \cite{UW2026}.

Two equations $W=1$ and $V=1$ over $G$ are called
\emph{equivalent} if there exists an automorphism
\[
\phi\in\Aut(F(Z)*G)
\]
fixing $G$ pointwise and satisfying $\phi(W)=V$
in $F(Z)*G$.
Equivalent equations are simultaneously solvable
or unsolvable.

The classification of quadratic equations is closely
related to the classification of compact surfaces.
Up to equivalence, renaming variables, and removing
unused variables, every quadratic equation can be
written in one of the following \emph{standard forms},
apart from the trivial equation
(see~\cite{Comerford1981,GrigorchukKurchanov1992}):
\begin{align}
\prod_{j=1}^k z_j^{-1}c_jz_j
&=1,
& k&\geq 1,
\label{eq:spherical}\\
\prod_{i=1}^g[x_i,y_i]
\prod_{j=1}^k z_j^{-1}c_jz_j
&=1,
& g&\geq 1,\quad k\geq 0,
\label{eq:orientable}\\
\prod_{i=1}^g x_i^2
\prod_{j=1}^k z_j^{-1}c_jz_j
&=1,
& g&\geq 1,\quad k\geq 0.
\label{eq:nonorientable}
\end{align}
Here $c_1,\ldots,c_k\in G$ are coefficients, and
the variables $x_i,y_i,z_j$ are pairwise distinct.
Equations of the form~\eqref{eq:spherical} are called
\emph{spherical}, equations of the
form~\eqref{eq:orientable} are called
\emph{orientable of genus $g$}, and equations of the
form~\eqref{eq:nonorientable} are called
\emph{nonorientable of genus $g$}.

These standard forms correspond, respectively,
to a sphere with $k$ open disks removed, an orientable
surface of genus $g$ with $k$ open disks removed,
and a nonorientable surface of genus $g$ with $k$
open disks removed.
The coefficients determine the labels of the boundary
components of the corresponding surface.

Throughout the paper, coefficients of equations over
a finitely generated group $G$ are given as words
over a fixed finite generating set of $G$ and its
inverses.
The length of an equation is the total number of
occurrences of generator and variable letters,
including their inverses.

The \emph{Diophantine problem for quadratic equations}
over $G$ is the problem of deciding whether a given
quadratic equation over $G$ admits a solution.
Its restriction to equations of the
form~\eqref{eq:spherical} is called the
\emph{spherical Diophantine problem}.

These problems generalize several fundamental
algorithmic problems of group theory.
In particular, the word and conjugacy problems
are special cases of the spherical Diophantine problem.


\subsection{Main results}
\label{se:main_result}

Our main result is a complete complexity classification
of the spherical Diophantine problem over finitely
generated partially commutative groups.

\begin{theorem*}[\ref{cor:spherical-classification}]
Let $\Gamma$ be a finite simplicial graph.
Then the following statements hold:
\begin{enumerate}
\item
If $\Gamma$ is complete, then the spherical
Diophantine problem over $G_\Gamma$ is solvable
in linear time.

\item
If $\Gamma$ is not complete, then the spherical
Diophantine problem over $G_\Gamma$ is $\NP$-complete.

\item
The uniform spherical Diophantine problem over
finitely generated partially commutative groups
is $\NP$-complete.
\end{enumerate}
\end{theorem*}

Thus, the spherical Diophantine problem exhibits
a complexity dichotomy: it is solvable in linear
time over finitely generated free abelian groups
and is $\NP$-complete over all nonabelian finitely
generated partially commutative groups.
In the uniform version of the problem, both the
defining graph $\Gamma$ and a spherical equation
over $G_\Gamma$ are given as input.
The complexity bound is therefore measured in terms
of their combined encoding size.

The lower complexity bound follows from the fact
that every nonabelian partially commutative group
contains a free subgroup of rank two generated by
two noncommuting canonical generators.
Such a subgroup is a retract of the ambient group,
which allows us to transfer the known $\NP$-hardness
result for spherical equations over free groups.

The main difficulty is establishing $\NP$-membership.
The geometric approach to quadratic equations over
free groups relies on controlling the combinatorial
complexity of solution diagrams.
Over partially commutative groups, the presence of
commutation relations introduces an additional
difficulty: even when the number of bands in a
solution diagram is bounded, the number of their
intersections is not immediately controlled.

Our approach avoids the need to bound the number
of commutation cells in solution diagrams.
We first characterize solvability of quadratic
equations in terms of systems of labeled, cooriented,
properly embedded arcs on compact surfaces.
The number of arcs is determined entirely by the
coefficient words, while the defining graph determines
which pairs of arcs are permitted to intersect.
For spherical equations, we then reduce the existence
of such an arc system to the weak realizability
problem for graphs in the plane, which was proved
to belong to $\NP$ by Schaefer, Sedgwick, and
\v{S}tefankovi\v{c}~\cite{SSS2003}.
This reduction provides polynomial-size certificates
of solvability without requiring polynomial bounds
on the lengths of solutions or on the area of
solution diagrams.
Furthermore, the construction is uniform with respect
to the defining graph.

The geometric characterization applies to quadratic
equations of arbitrary genus.
Extending the resulting complexity bound beyond the
spherical case remains an open problem addressed
by neither the present reduction nor the known
planar weak realizability theorem.

\subsection{Organization of the paper}

Section~\ref{se:preliminary} recalls the algebraic
properties of partially commutative groups used
throughout the paper.
In Section~\ref{se:lower-bounds}, we establish the
lower complexity bounds and treat the abelian case.
Section~\ref{se:geometry-of-equations} develops the
geometric characterization of solvability of
quadratic equations in terms of admissible arc systems.
Finally, in Section~\ref{se:NP-membership}, we reduce
the spherical case to planar weak realizability
and establish the main complexity classification.

\section{Algebraic preliminaries}
\label{se:preliminary}

\subsection{Canonical parabolic subgroups}
\label{se:definitionRAAG}

Throughout the paper, $\Gamma=(X,E)$ denotes a finite
simplicial graph, and
\[
G_\Gamma=
\langle X\mid [x,y]=1,\ \{x,y\}\in E\rangle
\]
denotes the associated partially commutative group.
The elements of $X$ are called the \emph{canonical
generators} of $G_\Gamma$.
For surveys of the algebraic and geometric properties
of partially commutative groups, we refer the reader
to~\cite{DuncanRemeslennikovTreier2019,Duncan2006CD}.

For a subset $Y\subseteq X$, denote by $\Gamma[Y]$
the subgraph of $\Gamma$ induced by $Y$.
The subgroup $\gp{Y}$ of $G_\Gamma$ is called
a \emph{canonical parabolic subgroup}.

\begin{proposition}
\label{pr:parabolic-retraction}
Let $Y\subseteq X$.
Then the canonical parabolic subgroup $\gp{Y}$ of
$G_\Gamma$ is naturally isomorphic to $G_{\Gamma[Y]}$.
Moreover, $\gp{Y}$ is a retract of $G_\Gamma$.
\end{proposition}

\begin{proof}
The inclusion $Y\hookrightarrow X$ induces a homomorphism
\[
\iota_Y\colon G_{\Gamma[Y]}\longrightarrow G_\Gamma.
\]
On the other hand, the assignment
\[
\rho_Y(x)=
\begin{cases}
x, & x\in Y,\\
1, & x\in X\setminus Y
\end{cases}
\]
respects the defining relations of $G_\Gamma$ and hence
extends to a homomorphism
\[
\rho_Y\colon G_\Gamma\longrightarrow G_{\Gamma[Y]}.
\]
Since
\[
\rho_Y\circ\iota_Y=\operatorname{id}_{G_{\Gamma[Y]}},
\]
the homomorphism $\iota_Y$ is injective.
Identifying $G_{\Gamma[Y]}$ with its image $\gp{Y}$
in $G_\Gamma$, we obtain the required retraction.
\end{proof}

In particular, any two nonadjacent vertices of $\Gamma$
generate a free subgroup of rank two that is a retract
of $G_\Gamma$.

\subsection{HNN decompositions}
\label{se:splitRAAG}

The combinatorial structure of $\Gamma$ determines
various algebraic decompositions of $G_\Gamma$.
For instance, if $\Gamma_1,\ldots,\Gamma_k$ are the
connected components of $\Gamma$, then
\[
G_\Gamma=
G_{\Gamma_1}*\cdots*G_{\Gamma_k}.
\]

Another useful decomposition is obtained by distinguishing
one of the canonical generators and regarding it as
the stable letter of an HNN extension.
Fix a vertex $x\in X$ and put
\[
\Gamma_x=\Gamma[X\setminus\{x\}],
\qquad
N_x=\Set{y\in X}{\{x,y\}\in E}.
\]
Thus, $\Gamma_x$ is obtained from $\Gamma$ by deleting
$x$ and all incident edges, while $N_x$ is the set
of neighbors of $x$.

\begin{proposition}
\label{pr:hnn1}
The subgroup $\gp{X\setminus\{x\}}$ of $G_\Gamma$
is naturally isomorphic to $G_{\Gamma_x}$, and
$\gp{N_x}$ is a canonical parabolic subgroup of
$G_{\Gamma_x}$.
\end{proposition}

\begin{proof}
Both assertions follow from
Proposition~\ref{pr:parabolic-retraction}.
\end{proof}

\begin{proposition}
\label{pr:hnn2}
The group $G_\Gamma$ admits the HNN decomposition
\[
G_\Gamma\simeq G_{\Gamma_x}\ast_{\varphi}x,
\]
where
\[
\varphi\colon\gp{N_x}\longrightarrow\gp{N_x}
\]
is the identity automorphism.
\end{proposition}

\begin{proof}
Let $E_x$ denote the edge set of $\Gamma_x$.
The defining presentation of $G_\Gamma$ can be
rewritten as
\[
G_\Gamma=
\left\langle
X\setminus\{x\},x
\ \middle|\
\begin{array}{ll}
[u,v]=1, & \{u,v\}\in E_x,\\
x^{-1}yx=y, & y\in N_x
\end{array}
\right\rangle.
\]
The first family of relations defines the base group
$G_{\Gamma_x}$, while the second states that conjugation
by $x$ acts trivially on $\gp{N_x}$.
This is precisely the defining presentation of the
indicated HNN extension.
\end{proof}

Consequently, every finitely generated partially
commutative group can be constructed from the trivial
group by a sequence of HNN extensions with identical
associated subgroups and identity associated
isomorphisms.
More precisely, enumerate the canonical generators
as $X=\{x_1,\ldots,x_n\}$ and put
\[
G_i=G_{\Gamma[\{x_1,\ldots,x_i\}]},
\qquad i=0,\ldots,n,
\]
where $G_0=1$.
Then
\[
G_i\simeq G_{i-1}\ast_{\varphi_i}x_i,
\qquad i=1,\ldots,n,
\]
where $\varphi_i$ is the identity automorphism of
the canonical parabolic subgroup
\[
\gp{N_{x_i}\cap\{x_1,\ldots,x_{i-1}\}}
\leq G_{i-1}.
\]

\section{Lower complexity bounds}
\label{se:lower-bounds}

In this section, we establish $\NP$-hardness of the
Diophantine problem for quadratic equations over
nonabelian partially commutative groups.
In fact, the lower bound already holds for spherical
equations.
In contrast, over finitely generated free abelian groups,
the Diophantine problem for arbitrary quadratic equations
is solvable in linear time.

\subsection{Equations over canonical parabolic subgroups}

The retraction property of canonical parabolic subgroups
allows us to transfer lower complexity bounds between
partially commutative groups.

\begin{proposition}
\label{pr:subgraph-reduction}
Let $Y\subseteq X$, and let $G_Y=\gp{Y}$ be the
corresponding canonical parabolic subgroup of $G_\Gamma$.
A system of equations with coefficients in $G_Y$
admits a solution in $G_\Gamma$ if and only if
it admits a solution in $G_Y$.
\end{proposition}

\begin{proof}
Every solution in $G_Y$ is also a solution in $G_\Gamma$.

Conversely, suppose that a system of equations
\[
W_i(z_1,\ldots,z_m)=1,
\qquad i=1,\ldots,k,
\]
with coefficients in $G_Y$ admits a solution
$(g_1,\ldots,g_m)$ in $G_\Gamma$.
By Proposition~\ref{pr:parabolic-retraction}, there
exists a retraction
\[
\rho_Y\colon G_\Gamma\longrightarrow G_Y.
\]
Since $\rho_Y$ fixes every coefficient of the system,
we have
\[
W_i(\rho_Y(g_1),\ldots,\rho_Y(g_m))
=
\rho_Y(W_i(g_1,\ldots,g_m))
=1
\]
for every $i=1,\ldots,k$.
Hence $(\rho_Y(g_1),\ldots,\rho_Y(g_m))$ is a solution
of the system in $G_Y$.
\end{proof}

\begin{corollary}
\label{co:subgraph-reduction}
Let $\Gamma'$ be an induced subgraph of $\Gamma$.
The Diophantine problem for quadratic equations over
$G_{\Gamma'}$ is linear-time reducible to the
Diophantine problem for quadratic equations over
$G_\Gamma$.
The same assertion holds for spherical equations.
\end{corollary}

\begin{proof}
By Proposition~\ref{pr:parabolic-retraction},
$G_{\Gamma'}$ is naturally isomorphic to a canonical
parabolic subgroup of $G_\Gamma$.
Consequently, an equation over $G_{\Gamma'}$ can be
regarded as an equation over $G_\Gamma$ without
modifying its coefficient words or variable occurrences.
By Proposition~\ref{pr:subgraph-reduction}, this
transformation preserves solvability.
It also preserves quadraticity and the standard form
of the equation.
The assertion follows.
\end{proof}

\subsection{Quadratic equations over free abelian groups}

\begin{proposition}
\label{pr:complete-Gamma}
Let $\Gamma$ be a finite complete graph.
Then the Diophantine problem for quadratic equations
over $G_\Gamma$ is solvable in linear time.
\end{proposition}

\begin{proof}
Since $\Gamma$ is complete, the group $G_\Gamma$
is a free abelian group with basis
$X=\{x_1,\ldots,x_n\}$.
Consider a quadratic equation
\[
W(z_1,\ldots,z_m)=1
\]
over $G_\Gamma$.
Since $G_\Gamma$ is abelian, the equation is equivalent to
\[
z_1^{\varepsilon_1}\cdots z_m^{\varepsilon_m}c=1,
\]
where $\varepsilon_i$ is the exponent sum of $z_i$
in $W$ and $c$ is the product of all coefficients
of $W$.
By quadraticity,
\[
\varepsilon_i\in\{-2,0,2\},
\qquad i=1,\ldots,m.
\]

If all $\varepsilon_i$ are zero, then the equation
is solvable if and only if $c=1$.
Otherwise, the equation is solvable if and only if
$c$ is a square in $G_\Gamma$.
Indeed, every product
$z_1^{\varepsilon_1}\cdots z_m^{\varepsilon_m}$
is a square, and every square can be obtained by
assigning a suitable value to a variable with
nonzero exponent sum and assigning the identity
to all remaining variables.
Writing
\[
c=x_1^{p_1}\cdots x_n^{p_n},
\]
we obtain the following solvability criterion:
\[
\begin{cases}
p_j=0
\quad (j=1,\ldots,n),
&
\text{if all $\varepsilon_i$ are zero},\\
p_j\equiv 0\pmod{2}
\quad (j=1,\ldots,n),
&
\text{otherwise}.
\end{cases}
\]

The exponent sums can be computed in a single pass
through the input word.
Under the standard encoding of variable indices,
the resulting algorithm runs in linear time in
the length of the equation.
\end{proof}

\subsection{NP-hardness over nonabelian partially commutative groups}

\begin{theorem}
\label{th:spherical-NP-hardness}
Let $\Gamma$ be a finite noncomplete simplicial graph.
Then the spherical Diophantine problem over $G_\Gamma$
is $\NP$-hard.
In particular, the Diophantine problem for quadratic
equations over $G_\Gamma$ is $\NP$-hard.
\end{theorem}

\begin{proof}
Since $\Gamma$ is not complete, it contains two
nonadjacent vertices $x,y\in X$.
Let $\Gamma'$ be the subgraph induced by $\{x,y\}$.
Then $G_{\Gamma'}$ is a free group of rank two.
By~\cite{Kharlampovich2010}, the spherical Diophantine
problem over $G_{\Gamma'}$ is $\NP$-hard.
By Corollary~\ref{co:subgraph-reduction}, this problem
is linear-time reducible to the spherical Diophantine
problem over $G_\Gamma$.
Hence the latter problem is $\NP$-hard.
Since every spherical equation is quadratic, the
Diophantine problem for quadratic equations over
$G_\Gamma$ is also $\NP$-hard.
\end{proof}

Thus, among finitely generated partially commutative
groups, the Diophantine problem for quadratic equations
is solvable in linear time in the abelian case and
is $\NP$-hard in the nonabelian case.
The latter bound already holds for spherical equations.

\section{Geometry of quadratic equations}
\label{se:geometry-of-equations}

In this section, we establish a geometric characterization
of solvability of quadratic equations over partially
commutative groups.
Our approach is motivated by the geometric treatment
of quadratic equations over free groups developed by
Olshanskii~\cite{Olshanskii1990} and subsequently used
in~\cite{Kharlampovich2010} to establish $\NP$-membership
of the corresponding Diophantine problem.

We first recall the interpretation of quadratic equations
in terms of maps from compact surfaces to presentation
complexes.
We then specialize this interpretation to partially
commutative groups and characterize solvability in
terms of systems of labeled, cooriented arcs.

\subsection{Quadratic equations and compact surfaces}
\label{se:tiling}

Let $G=\gpr{X}{R}$ be a finitely presented group,
and let $K_G$ be the corresponding presentation complex.
Thus, $K_G$ has a single vertex, an oriented edge for
each generator $x\in X$, and a $2$-cell for each
defining relator $r\in R$.
In particular,
\[
\pi_1(K_G)\simeq G.
\]

Let $\mathcal{E}$ be a quadratic equation in one
of the standard forms~\eqref{eq:spherical},
\eqref{eq:orientable}, or~\eqref{eq:nonorientable},
with coefficients $c_1,\ldots,c_k$.
We associate with $\mathcal{E}$ a compact connected
surface $S_{\mathcal{E}}$ with $k$ boundary components
as follows:
\begin{itemize}
\item
if $\mathcal{E}$ is spherical, then $S_{\mathcal{E}}$
is a sphere with $k$ open disks removed;

\item
if $\mathcal{E}$ is orientable of genus $g$, then
$S_{\mathcal{E}}$ is an orientable surface of genus $g$
with $k$ open disks removed;

\item
if $\mathcal{E}$ is nonorientable of genus $g$, then
$S_{\mathcal{E}}$ is a nonorientable surface of genus $g$
with $k$ open disks removed.
\end{itemize}

Denote the boundary components of $S_{\mathcal{E}}$
by $B_1,\ldots,B_k$.
Fix a standard polygonal representation of
$S_{\mathcal{E}}$ corresponding to the standard
form of $\mathcal{E}$.
The unpaired boundary paths of the polygon correspond
to the boundary components $B_1,\ldots,B_k$,
while the paired sides correspond to the variables
of $\mathcal{E}$.
The polygonal representation determines a basepoint
and a direction of traversal on each boundary component.
In the orientable case, these directions are chosen
to agree with the boundary orientations induced by
an orientation of $S_{\mathcal{E}}$.

Each coefficient word $c_j$ determines a map
\[
f_j\colon B_j\longrightarrow K_G
\]
reading $c_j$ in the prescribed direction, starting
at the chosen basepoint.

\begin{definition}
A \emph{solution map} for $\mathcal{E}$ is a continuous
map
\[
f\colon S_{\mathcal{E}}\longrightarrow K_G
\]
such that
\[
f|_{B_j}=f_j,
\qquad j=1,\ldots,k.
\]
\end{definition}

\begin{theorem}
\label{th:surface-characterization}
A quadratic equation $\mathcal{E}$ over $G$ admits
a solution if and only if it admits a solution map.
\end{theorem}

\begin{proof}
Suppose first that $\mathcal{E}$ admits a solution.
Consider the standard polygonal representation of
$S_{\mathcal{E}}$.
Map each paired side to a loop in $K_G$ representing
the element assigned to the corresponding variable,
with the direction of traversal determined by the
sign of the variable occurrence.
Map the unpaired boundary paths according to the
prescribed coefficient maps.

Since the given assignment is a solution of
$\mathcal{E}$, the resulting boundary loop of the
polygon represents the identity in $G$.
Consequently, the boundary map extends to the
entire polygon.
The maps on paired sides agree under the prescribed
identifications.
Identifying these sides therefore yields a solution
map
\[
f\colon S_{\mathcal{E}} \longrightarrow K_G.
\]

Conversely, suppose that $\mathcal{E}$ admits a
solution map $f$.
By a homotopy relative to the boundary, we may assume
that $f$ maps the vertices of the standard polygonal
representation to the unique vertex of $K_G$.
Cutting $S_{\mathcal{E}}$ along the corresponding
system of curves and arcs yields a polygon.
The images of its paired sides are loops in $K_G$
and hence determine elements of $G$ corresponding
to the variables of $\mathcal{E}$.
Since the boundary loop of the polygon extends over
its interior, it represents the identity in $G$.
Thus, the elements determined by the paired sides
constitute a solution of $\mathcal{E}$.
\end{proof}

\subsection{Diagrams and dual curves}
\label{se:geometryofRAAG}

Let $\Gamma=(X,E)$ be a finite simplicial graph,
and let $K_\Gamma$ denote the presentation complex
associated with the standard presentation
\[
G_\Gamma=
\langle X\mid [x,y]=1,\ \{x,y\}\in E\rangle.
\]
Its $2$-cells are squares corresponding to the
defining commutation relations.

A diagram over this presentation on a compact
surface $S$ is a cellular decomposition of $S$
whose oriented edges are labeled by elements of
$X^{\pm1}\cup\{1\}$.
Reversing the orientation of an edge inverts its
label.
The boundary label of each $2$-cell, after deleting
trivial labels, is either a cyclic permutation of
a defining commutation relator or its inverse,
the empty word, or a word of the form
$x^\varepsilon x^{-\varepsilon}$.
Cells of the first type are called \emph{commutation
cells}, while cells of the remaining types are called
\emph{$0$-cells}.
The latter allow subdivisions and modifications of
the cellular structure without introducing additional
defining relations.

Let $A$ be such a diagram on $S$.
In each commutation cell corresponding to a relation
$[x,y]=1$, draw two intersecting arcs connecting
the midpoints of the two pairs of equally labeled
generator edges.
Label these arcs by $x$ and $y$, respectively.

Similarly, in a $0$-cell containing two nontrivial
edges, draw an arc connecting their midpoints and
label it by the corresponding generator.
No arcs are drawn in $0$-cells whose edges all
have trivial labels.

Joining these arcs across common edges produces
a finite collection of labeled curves on $S$,
called the \emph{dual curves} of $A$.
A dual curve labeled by $x$ is called an
\emph{$x$-curve}.

Each dual curve is naturally cooriented: its
transverse direction is determined by the positive
orientation of the generator edges that it crosses.
These transverse directions are compatible across
adjacent cells.

The dual curves satisfy the following properties:
\begin{enumerate}
\item
Each dual curve is either a properly embedded arc
or an embedded two-sided simple closed curve.

\item
Distinct dual curves with the same label are disjoint.

\item
Dual curves with distinct labels $x$ and $y$
can intersect only if $\{x,y\}\in E$.

\item
All intersections are transverse, and no three
dual curves intersect at a common point.

\item
Every occurrence of a letter $x^{\pm1}$ in a boundary
label is the endpoint of exactly one $x$-curve.
\end{enumerate}
In particular, for each $x\in X$, the union of the
$x$-curves is a properly embedded cooriented
$1$-dimensional submanifold of $S$.

\subsection{Bands and annuli}
\label{se:bands-and-annuli}

The dual-curve description provides a convenient
way to define bands in diagrams over partially
commutative groups.

Let $\gamma$ be an $x$-curve.
A sufficiently small regular neighborhood of $\gamma$
is called an \emph{$x$-band}.
If $\gamma$ is an arc, its regular neighborhood
is a rectangle.
If $\gamma$ is a closed curve, its regular neighborhood
is an annulus, and the corresponding band is called
an \emph{$x$-annulus}.
The coorientation of $\gamma$ distinguishes the
two longitudinal sides of the band, called its
\emph{top} and \emph{bottom}.
For a band $\tau$, these sides are denoted by
$\mathrm{top}(\tau)$ and $\mathrm{bot}(\tau)$,
respectively.
Each crossing of $\gamma$ with a $y$-curve contributes
the same letter $y^{\pm1}$ to the labels of the two
longitudinal sides, when read in the same direction.
Since such a crossing is possible only if
$\{x,y\}\in E$, both sides read the same word over
$N_x^{\pm1}$.

\begin{figure}
\centering
\begin{tikzpicture}[x=1cm,y=1cm,line width=0.6pt,
  font=\small,line cap=round,line join=round,>=stealth]
  \draw (0,-0.7) rectangle (6.6,0.7);
  \draw[dashed,line width=0.7pt] (0,0) -- (6.6,0);

  \foreach \i in {0,...,6}{
    \pgfmathsetmacro{\a}{1.1*\i}
    \draw (\a,-0.7) -- (\a,0.7);
    \draw[->] (\a,-0.16) -- (\a,0.28);
    \node[left,inner sep=2pt] at (\a,-0.38) {$x$};
  }
  \foreach \i in {1,...,6}{
    \pgfmathsetmacro{\a}{1.1*\i-0.55}
    \draw[->] (\a-0.20,0.7) -- (\a+0.20,0.7);
    \draw[->] (\a-0.20,-0.7) -- (\a+0.20,-0.7);
    \node[above] at (\a,0.77) {$y_{\i}$};
    \node[below] at (\a,-0.77) {$y_{\i}$};
  }

  \foreach \a in {0,6.6}{
    \draw (\a,-1.13) -- (\a,-0.7);
    \draw (\a,0.7) -- (\a,1.13);
    \fill (\a,0) circle (1.1pt);
    \node[above] at (\a,1.16) {$\partial S$};
  }
  \node[fill=white,inner sep=1.5pt] at (2.75,0) {$\gamma$};
  \node at (4.95,0.36) {$\tau$};
  \node at (3.3,1.40) {$\mathrm{top}(\tau)$};
  \node at (3.3,-1.40) {$\mathrm{bot}(\tau)$};
\end{tikzpicture}
\caption{$x$-curve, $w_{\mathrm{top}(\tau)}=w_{\mathrm{bot}(\tau)} = y_1\cdots y_6,\qquad y_i\in N_x^{\pm1}$.}
\label{fig:x-band}
\end{figure}
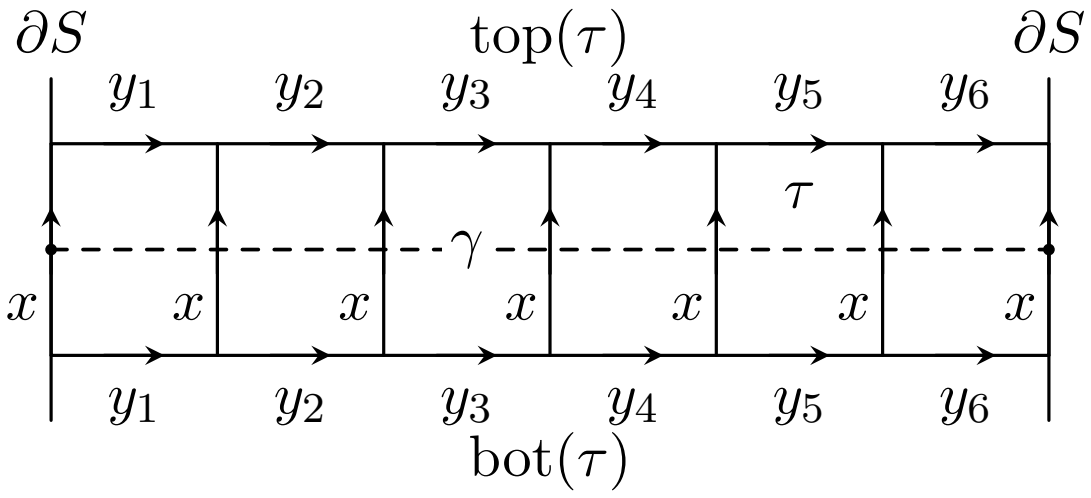

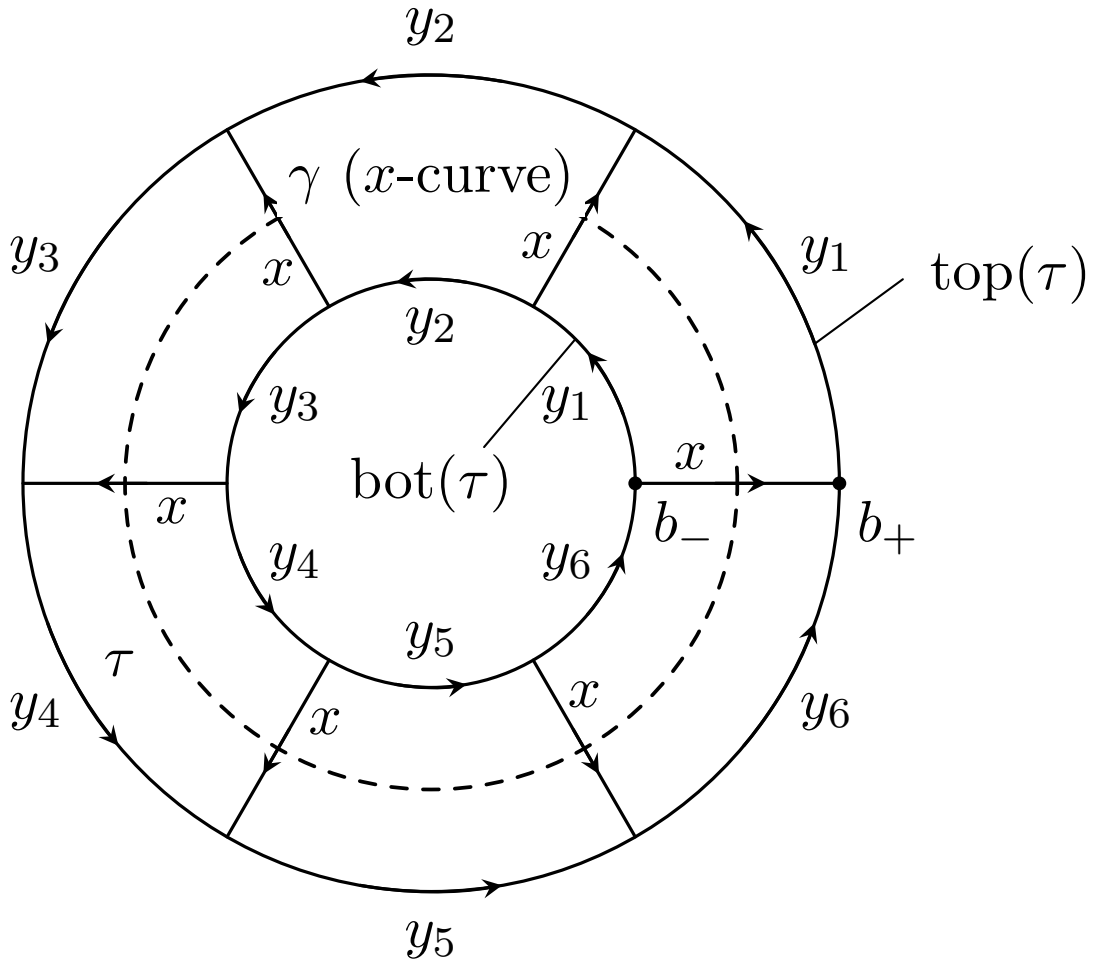
\begin{figure}
\centering

\begin{tikzpicture}[x=1cm,y=1cm,line width=0.6pt,
  font=\small,line cap=round,line join=round,>=stealth]
  \draw (0,0) circle (2.7);
  \draw (0,0) circle (1.35);
  \draw[dashed,line width=0.7pt] (0,0) circle (2.025);

  \foreach \a in {0,60,...,300}{
    \draw (\a:1.35) -- (\a:2.7);
    \draw[->] (\a:1.88) -- (\a:2.22);
    \node at ({1.715*cos(\a)-0.18*sin(\a)},
              {1.715*sin(\a)+0.18*cos(\a)}) {$x$};
  }

  \foreach \i in {1,...,6}{
    \pgfmathsetmacro{\a}{60*\i-30}
    \pgfmathsetmacro{\b}{\a-10}
    \pgfmathsetmacro{\c}{\a+10}
    \draw[->] (\b:2.7)
      arc[start angle=\b,end angle=\c,radius=2.7];
    \draw[->] (\b:1.35)
      arc[start angle=\b,end angle=\c,radius=1.35];
    \node at (\a:3.02) {$y_{\i}$};
    \node at (\a:1.04) {$y_{\i}$};
  }

  \fill (2.7,0) circle (1.3pt);
  \fill (1.35,0) circle (1.3pt);
  \node[below right,inner sep=3pt] at (2.7,0) {$b_+$};
  \node[below right,inner sep=3pt] at (1.35,0) {$b_-$};

  \node[fill=white,inner sep=2pt] at (0,2.025)
    {$\gamma$ ($x$-curve)};
  \node at (210:2.38) {$\tau$};
  \node at (0,0) {$\mathrm{bot}(\tau)$};
  \draw[line width=0.4pt] (0.35,0.24) -- (45:1.35);
  \node[right] at (3.15,1.38) {$\mathrm{top}(\tau)$};
  \draw[line width=0.4pt] (3.12,1.35) -- (20:2.7);
\end{tikzpicture}
\caption{$x$-annulus, read counterclockwise from $b_+$ and $b_-$, respectively.}
\label{fig:x-annuli}
\end{figure}

Algebraically, this reflects the fact that in the
HNN decomposition
\[
G_\Gamma\simeq G_{\Gamma_x}\ast_\varphi x
\]
of Proposition~\ref{pr:hnn2}, the associated
isomorphism
\[
\varphi\colon\gp{N_x}\longrightarrow\gp{N_x}
\]
is the identity.
In particular, the labels of the longitudinal sides
of an $x$-band represent elements of the canonical
parabolic subgroup $\gp{N_x}$.
This restriction must be taken into account when
reconstructing diagrams from their bands and
complementary components.

Throughout the paper, bands are associated with
entire connected dual curves.
Distinct $x$-bands can therefore be chosen to have
disjoint regular neighborhoods.
Bands corresponding to distinct generators may
intersect only when the corresponding generators
commute.

\subsection{Admissible systems of curves}
\label{se:admissible-curves}

Let $\mathcal{E}$ be a quadratic equation over
$G_\Gamma$, and let $S=S_{\mathcal{E}}$ be the
associated compact surface.
For every occurrence of a letter $x^\varepsilon$,
where $x\in X$ and $\varepsilon\in\{-1,1\}$,
in a coefficient word $c_j$, mark a point on
the corresponding boundary component $B_j$.
The marked points are arranged in the order in
which the corresponding letters occur in $c_j$,
with respect to the prescribed direction of traversal
of $B_j$.
Each marked point is assigned the corresponding
generator label and sign.

A \emph{coorientation} of an embedded curve is
a continuous choice of a transverse direction
along the curve.
At an endpoint of a properly embedded cooriented
arc, the coorientation determines a sign relative
to the prescribed direction of traversal of the
boundary: the sign is positive if the boundary
traversal crosses the arc in its positive transverse
direction, and negative otherwise.

\begin{definition}
\label{def:admissible-curves}
An \emph{admissible system of curves} on $S$ is a
finite collection $\mathcal{C}$ of labeled cooriented
curves satisfying the following conditions:
\begin{enumerate}
\item
Each curve is either a properly embedded arc
or an embedded two-sided simple closed curve.

\item
Every marked boundary point is the endpoint of
exactly one arc, and every arc endpoint is a
marked boundary point.

\item
The label and induced sign of each arc endpoint
agree with the label and sign of the corresponding
marked boundary point.

\item
Distinct curves labeled by $x$ and $y$ may
intersect only if $\{x,y\}\in E$.

\item
All intersections are transverse, and no three
curves intersect at a common point.
\end{enumerate}
An admissible system of curves containing no
closed curves is called an \emph{admissible arc system}.
\end{definition}

Since $\Gamma$ is simplicial, condition~(4) implies,
in particular, that distinct curves with the same
label are disjoint.

\begin{proposition}
\label{pr:curve-characterization}
A quadratic equation $\mathcal{E}$ over $G_\Gamma$
admits a solution if and only if there exists
an admissible system of curves on $S_{\mathcal{E}}$.
\end{proposition}

\begin{proof}
Suppose first that $\mathcal{E}$ admits a solution.
Substituting words representing the elements assigned
to its variables yields a word $W$ over $X^{\pm1}$
such that
\[
W=_{G_\Gamma}1.
\]

Recall that a word representing the identity in
a partially commutative group can be reduced to
the empty word by cancellations of adjacent mutually
inverse letters and interchanges of adjacent letters
whose generator labels are distinct and commute.
Such a reduction determines a system of labeled,
cooriented arcs in a disk whose boundary reads $W$.
Indeed, each letter occurrence is followed through
the sequence of interchanges until it is canceled
with a mutually inverse occurrence.
Connecting the trajectories of the two canceled
letters produces a cooriented arc.
Interchanges of adjacent commuting letters give
rise to transverse crossings of the corresponding
arcs.
Consequently, arcs with the same label are disjoint,
and arcs with distinct labels can intersect only
if the corresponding generators commute.

Regard the disk as the standard polygonal
representation of $S_{\mathcal{E}}$.
The two sides corresponding to each variable are
labeled by copies of the same word, with directions
determined by the signs of the variable occurrences.
Identify the paired sides, matching corresponding
letter occurrences.
The arcs concatenate across the identified sides,
and their coorientations agree under these
identifications.
Since the arcs carrying any fixed generator label
are disjoint, the resulting connected curves are
embedded.
Each is either a properly embedded arc with
endpoints at marked boundary points or an embedded
closed curve.
The closed curves are two-sided because their
coorientations are globally defined.
After smoothing the curves along the identified
sides, we obtain an admissible system of curves
on $S_{\mathcal{E}}$.

Conversely, suppose that $\mathcal{C}$ is an
admissible system of curves on $S=S_{\mathcal{E}}$.
We construct a solution map
\[
f\colon S\longrightarrow K_\Gamma.
\]
Choose pairwise disjoint small rectangular
neighborhoods of the intersection points of
the curves.
Outside these neighborhoods, 
choose sufficiently
thin strips along the curves, with pairwise disjoint
interiors.
Map each strip corresponding to a curve labeled
by $x$ to the generator loop labeled by $x$.
The map is constant in the longitudinal direction
and traverses the generator loop once in the
positive transverse direction determined by the
coorientation.
At an intersection of curves labeled by $x$ and $y$,
the boundary of the corresponding rectangular
neighborhood is mapped to a word of the form
\[
x^\varepsilon y^\delta
x^{-\varepsilon}y^{-\delta},
\qquad
\varepsilon,\delta\in\{-1,1\},
\]
up to cyclic permutation and inversion.
By admissibility, $\{x,y\}\in E$.
Hence this boundary map extends over the rectangle
using the commutation $2$-cell corresponding to
$[x,y]=1$.

Map the complement of the strips and intersection
neighborhoods to the unique vertex of $K_\Gamma$.
The resulting maps agree on their common boundaries
and therefore define a continuous map
\[
f\colon S\longrightarrow K_\Gamma.
\]
By construction, the restriction of $f$ to each
boundary component reads the corresponding
coefficient word with the prescribed signs and
in the prescribed order.
Thus, $f|_{B_j}$ is homotopic to the prescribed
boundary map $f_j$, relative to the chosen basepoint.

Using the homotopy extension property for the pair
$(S,\partial S)$, we may modify $f$ so that
\[
f|_{B_j}=f_j,
\qquad j=1,\ldots,k.
\]
The resulting map is a solution map for $\mathcal{E}$.
By Theorem~\ref{th:surface-characterization},
the equation $\mathcal{E}$ admits a solution.
\end{proof}

\begin{figure}
\centering
\begin{tikzpicture}[
  x=0.82cm,y=0.82cm,
  font=\small,
  >=stealth,
  line cap=round,
  line join=round,
  line width=0.65pt
]
  \node at (4.90,4.10)
    {$\mathcal E:\quad
      z_1^{-1}c_1z_1\,z_2^{-1}c_2z_2\,c_3=1$};

  \node at (4.90,3.47)
    {$c_1=x,\quad c_2=y,\quad c_3=y^{-1}x^{-1},
      \qquad \{x,y\}\in E$};

  \node at (0,2.72)
    {(a) Solution $\varphi$};
  \node at (9.80,2.72)
    {(b) Admissible curves $\mathcal C_\varphi$};

  \foreach \h in {0,9.80}{
    \begin{scope}[shift={(\h,0)}]
      \fill[black!4,even odd rule]
        (0,0) ellipse (3 and 2.20)
        (-1.15,0) circle (0.50)
        (1.15,0) circle (0.50);

      \draw[line width=0.95pt]
        (0,0) ellipse (3 and 2.20);
      \draw[line width=0.95pt]
        (-1.15,0) circle (0.50);
      \draw[line width=0.95pt]
        (1.15,0) circle (0.50);

      \node at (-1.15,0) {$c_1$};
      \node at (1.15,0) {$c_2$};
      \node at (0,-2.58) {$c_3$};
      \node at (0,1.65) {$S_{\mathcal E}$};

      \foreach \a in {-3,-1.65,1.65,3}{
        \fill (\a,0) circle (1.5pt);
      }
      \node[left]  at (-3.06,0) {$x^{-1}$};
      \node[right] at (3.06,0)  {$y^{-1}$};
      \node[above] at (-1.68,0.11) {$x$};
      \node[above] at (1.68,0.11)  {$y$};

      \fill (0,-2.20) circle (1.25pt);
      \node[right,font=\footnotesize]
        at (0.10,-2.13) {$p$};

      \draw[black!45,densely dotted]
        (-1.15,-0.50) -- (0,-2.20);
      \draw[black!45,densely dotted]
        (1.15,-0.50) -- (0,-2.20);

      \draw[black!45,->]
        (-0.46,-1.52) -- (-0.322,-1.724);
      \draw[black!45,->]
        (0.46,-1.52) -- (0.322,-1.724);

      \node[left]  at (-0.91,-1.15) {$z_1$};
      \node[right] at (0.91,-1.15)  {$z_2$};

      \draw[->,thin] (0.93,-2.092)
        arc[
          start angle=-71.94,
          end angle=-58,
          x radius=3,
          y radius=2.20
        ];
    \end{scope}
  }

  \draw[->,line width=0.90pt]
    (4.03,0.48) -- (5.77,0.48);

  \node[above,font=\footnotesize]
    at (4.90,0.77) {reduce $W_\varphi$};

  \node[below,align=center,font=\footnotesize]
    at (4.90,-0.38)
    {trace letters\\and reglue};

  \begin{scope}[shift={(9.80,0)}]
    \draw[line width=0.90pt]
      (-3,0) -- (-1.65,0);
    \draw[dashed,line width=0.90pt]
      (1.65,0) -- (3,0);

    \draw[dashed,line width=0.90pt]
      (-1.15,0) circle (0.80);
    \draw[line width=0.90pt]
      (1.15,0) circle (0.80);

    \node[above] at (-2.54,0.39) {$\alpha_x$};
    \node[above] at (2.48,0.17)  {$\alpha_y$};
    \node[above] at (-1.15,0.87) {$\beta_y$};
    \node[above] at (1.15,0.87)  {$\beta_x$};

    \draw[->] (-2.54,0) -- (-2.54,0.34);
    \draw[->] (2.52,0)  -- (2.52,-0.34);
    \draw[->] (-0.5843,0.5657) -- (-0.38,0.77);
    \draw[->] (0.5843,0.5657)  -- (0.38,0.77);
  \end{scope}

  \node at (0,-3.22)
    {$\varphi(z_1)=y,\qquad \varphi(z_2)=x$};

  \node at (9.80,-3.22)
    {$\mathcal C_\varphi
      =\{\alpha_x,\alpha_y,\beta_x,\beta_y\}$};

  \node at (4.90,-4.08)
    {$W_\varphi
      =y^{-1}xy\,x^{-1}yx\,y^{-1}x^{-1}
      =_{G_\Gamma}1$};
\end{tikzpicture}
\caption{Construction of an admissible curve system on $S_{\mathcal E}$
from a solution $\varphi$. Tracing letters through a reduction of
$W_\varphi$ to the empty word and identifying the paired variable sides
produces the system $\mathcal C_\varphi$.}
\label{fig:admissible system}
\end{figure}


\subsection{Elimination of closed curves}
\label{se:annulus-removal}

An important feature of the preceding characterization
is that closed curves can be eliminated without
changing the underlying surface or its marked
boundary points.

\begin{proposition}
\label{pr:annulus-removal}
Let $\mathcal{C}$ be an admissible system of curves
on a compact surface $S$.
Then the collection obtained from $\mathcal{C}$
by deleting all its closed curves is an admissible
arc system on $S$.
\end{proposition}

\begin{proof}
Deleting closed curves does not change the set of
arc endpoints, their labels, or their induced signs.
Moreover, it cannot introduce new intersections
between the remaining curves.
Consequently, all conditions of
Definition~\ref{def:admissible-curves} remain satisfied.
\end{proof}

This operation can be interpreted as the elimination
of annular bands from a solution diagram.
However, it does not require cutting or capping
the underlying surface.
Instead, one deletes the corresponding dual curves
and reconstructs a solution map from the remaining
arc system.
In particular, the operation preserves the topological
type of the surface and applies equally to orientable
and nonorientable equations.

\begin{theorem}
\label{th:no-annuli}
Let $\mathcal{E}$ be a quadratic equation over
a partially commutative group $G_\Gamma$.
Then $\mathcal{E}$ admits a solution if and only if
there exists an admissible arc system on
$S_{\mathcal{E}}$.
\end{theorem}

\begin{proof}
If $\mathcal{E}$ admits a solution, then
Proposition~\ref{pr:curve-characterization}
provides an admissible system of curves on
$S_{\mathcal{E}}$.
By Proposition~\ref{pr:annulus-removal}, deleting
all closed curves yields an admissible arc system.

Conversely, every admissible arc system is an
admissible system of curves.
Hence the converse follows directly from
Proposition~\ref{pr:curve-characterization}.
\end{proof}

For each $x\in X$, denote by $\ell_x$ the total
number of occurrences of $x^{\pm1}$ in the
coefficient words $c_1,\ldots,c_k$, and put
\[
L=\sum_{j=1}^k |c_j|
 =\sum_{x\in X}\ell_x.
\]

\begin{corollary}
\label{co:number-of-arcs}
If $\mathcal{E}$ admits a solution, then it admits
an admissible arc system containing exactly
$\ell_x/2$ arcs labeled by $x$, for every $x\in X$.
In particular, the total number of arcs is $L/2$.
\end{corollary}

\begin{proof}
By Theorem~\ref{th:no-annuli}, there exists an
admissible arc system on $S_{\mathcal{E}}$.
Every marked boundary point is the endpoint of
exactly one arc, and each arc has exactly two
endpoints carrying the same generator label.
The assertion follows.
\end{proof}

Thus, the number of arcs in an admissible arc
system is determined entirely by the coefficient
words and is independent of the lengths of the
elements assigned to the variables.
The remaining difficulty is to describe the
configuration of these arcs on $S_{\mathcal{E}}$.
Although their number is bounded linearly by
the total coefficient length, the preceding
arguments provide no bound on the number of
their intersections.
In the next section, we show that, for surfaces
of genus zero, the existence of an admissible
arc system can nevertheless be certified in
polynomial time.

\section{Spherical equations}
\label{sec:spherical}
\label{se:NP-membership}

In this section, we establish $\NP$-membership of
the spherical Diophantine problem over partially
commutative groups.
The complexity bound is uniform with respect to
the defining graph.
By Theorem~\ref{th:no-annuli}, a spherical equation
admits a solution if and only if the corresponding
compact surface of genus zero admits an admissible
arc system.
Although the number of arcs is bounded by the
total coefficient length, the preceding arguments
provide no bound on the number of their intersections.
To overcome this difficulty, we reduce the existence
of an admissible arc system to the weak realizability
problem for graphs in the plane, which was shown
to belong to $\NP$ by Schaefer, Sedgwick, and
\v{S}tefankovi\v{c}~\cite{SSS2003}.

\subsection{Boundary matchings}
\label{subsec:admissible-arcs}
\label{se:boundary-matchings}

Consider a spherical equation
\[
\mathcal{E}:\qquad
\prod_{j=1}^k z_j^{-1}c_jz_j=1
\]
over $G_\Gamma$, and put
\[
L=\sum_{j=1}^k |c_j|.
\]
Let $S=S_{\mathcal{E}}$ be the associated compact
oriented surface of genus zero, and let $Q$ be
the set of marked boundary points introduced
in Section~\ref{se:admissible-curves}.
For each $p\in Q$, denote its generator label
by $\lambda(p)$ and its sign by $\varepsilon(p)$.
In particular, $|Q|=L$.

Since the boundary components of $S$ carry the
induced boundary orientations, the two endpoints
of a cooriented properly embedded arc have
opposite induced signs.
Conversely, prescribing opposite signs at the
endpoints of such an arc uniquely determines
its coorientation.

\begin{definition}
\label{def:boundary-matching}
A \emph{boundary matching} of $Q$ is a partition
$\mathcal{P}$ of $Q$ into two-element subsets
such that
\[
\lambda(p)=\lambda(q)
\qquad\text{and}\qquad
\varepsilon(p)=-\varepsilon(q)
\]
for every $\{p,q\}\in\mathcal{P}$.
For $a=\{p,q\}\in\mathcal{P}$, denote the common
generator label of its two points by $\lambda(a)$.
\end{definition}

Every admissible arc system on $S$ determines
a boundary matching.
Conversely, given a boundary matching $\mathcal{P}$,
a collection of properly embedded arcs connecting
the prescribed pairs determines an admissible arc
system provided that two distinct arcs may intersect
only when their generator labels are adjacent
in $\Gamma$.
Thus, the generator labels and coorientations
introduce no additional constraints once the
boundary matching has been fixed.

A boundary matching can be specified using
$O(L\log(L+2))$ bits, and its correctness can
be checked in polynomial time.
It remains to determine whether a prescribed
matching can be realized by arcs satisfying
the required intersection restrictions.

\subsection{Weak realizability of graphs}
\label{se:weak-realizability}

Let $H=(U,F)$ be a finite simple graph, and let
\[
R\subseteq\binom{F}{2}
\]
be a collection of unordered pairs of distinct edges.
A drawing of $H$ in the plane assigns distinct
points to its vertices and simple arcs to its
edges, with the endpoints of each arc corresponding
to the endpoints of the associated edge.
The interior of an edge arc contains no vertex
points.
We assume that drawings are in general position:
intersections between edge interiors are transverse,
and no three edge interiors intersect at a common
point.

\begin{definition}
A drawing of $H$ is called a \emph{weak realization}
of $(H,R)$ if two distinct edges may intersect
in their interiors only when their pair belongs
to $R$.
The pair $(H,R)$ is called \emph{weakly realizable}
if it admits a weak realization in the plane.
\end{definition}

Notice that pairs belonging to $R$ are permitted,
but not required, to intersect.
The \emph{weak realizability problem} consists of
deciding, given $H$ and $R$, whether $(H,R)$ is
weakly realizable.
We use the following result.

\begin{theorem}[{\cite{SSS2003}}]
\label{th:weak-realizability-NP}
The weak realizability problem for graphs in the
plane belongs to $\NP$.
\end{theorem}

Weak realizability in the plane is equivalent to
weak realizability on the sphere.
Indeed, every drawing in the plane can be regarded
as a drawing on the sphere, and every finite
drawing on the sphere avoids a point whose removal
identifies the remaining surface with the plane.

\subsection{Realization of prescribed arc systems}
\label{subsec:arc-realizability}
\label{se:arc-realizability}

We now establish a topological realization result
that allows us to apply
Theorem~\ref{th:weak-realizability-NP}
to spherical equations.
Let $S$ be a compact connected oriented surface
of genus zero with boundary components
$B_1,\ldots,B_k$, where $k\geq 1$.
Let $Q$ be a finite set of marked points on
$\partial S$, let $\mathcal{P}$ be a partition
of $Q$ into two-element subsets, and let
\[
R\subseteq\binom{\mathcal{P}}{2}.
\]

A collection of properly embedded arcs
\[
\mathcal{A}=\{\alpha_a\mid a\in\mathcal{P}\}
\]
is called a \emph{realization of $(\mathcal{P},R)$
on $S$} if the following conditions hold:
\begin{enumerate}
\item
For every $a\in\mathcal{P}$, the endpoints of
$\alpha_a$ are precisely the two points of $a$.

\item
The arcs are in general position.

\item
For distinct $a,b\in\mathcal{P}$, the arcs
$\alpha_a$ and $\alpha_b$ may intersect only
if $\{a,b\}\in R$.
\end{enumerate}
The corresponding \emph{arc realization problem}
asks whether such a collection of arcs exists.

Since $S$ has genus zero, its marked topological
type is determined by the boundary components
and the cyclic order of the marked points on
each component, taken with respect to the induced
boundary orientations.
We use this description to encode the surface.

\begin{lemma}\label{lem:planar-arc-realization}
The arc realization problem on compact connected
oriented surfaces of genus zero is polynomial-time
reducible to the weak realizability problem for
graphs in the plane.
In particular, it belongs to $\NP$.
\end{lemma}

\begin{proof}
Given an instance $(S,Q,\mathcal{P},R)$ of the
arc realization problem, we construct, in polynomial
time, a finite simple graph $H$ and a collection
\[
R_H\subseteq\binom{E(H)}{2}
\]
such that $(\mathcal{P},R)$ admits a realization
on $S$ if and only if $(H,R_H)$ is weakly realizable.

The main idea is to encode the marked surface $S$
by a triangulation of the sphere whose underlying
graph has a unique embedding up to homeomorphism.
Additional edges encode the prescribed arcs,
while restrictions on edge crossings ensure that
these arcs lie in $S$ and satisfy the prescribed
intersection conditions.

\medskip
\noindent
\textbf{Construction of the triangulation.}
Cap each boundary component $B_i$ of $S$ by a disk
$D_i$, obtaining a sphere
\[
\widehat S=S\cup D_1\cup\cdots\cup D_k.
\]

We construct a simplicial triangulation $T$ of
$\widehat S$ satisfying the following conditions:
\begin{enumerate}
\item
Each capping disk $D_i$ is a subcomplex of $T$.

\item
Every marked point of $Q$ is a vertex of $T$.

\item
No two marked vertices are adjacent in $T$.

\item
Every edge incident to a marked vertex on $B_i$
is contained in $D_i$.

\item
The number of simplices of $T$ is $O(|Q|+k)$.
\end{enumerate}

Start with a simplicial triangulation of the sphere
having at least $k$ triangular faces and $O(k)$
simplices.
Inside each of $k$ distinct faces, introduce a
smaller triangular disk and triangulate the region
between the boundaries of the two triangles.
This produces a triangulation containing $k$
pairwise vertex-disjoint triangular disk subcomplexes,
still with $O(k)$ simplices.

For each $i=1,\ldots,k$, put
\[
m_i=\max\{3,|Q\cap B_i|\}.
\]
Subdivide the boundary of the $i$-th disk into
$m_i$ edges, extending the subdivisions to the
adjacent triangles outside the disk.
Triangulate the interior of the disk by introducing
a central vertex and joining it to every boundary
vertex.
In particular, distinct boundary edges are incident
to distinct triangles on the disk side.

Since
\[
\sum_{i=1}^k m_i\leq |Q|+3k,
\]
the resulting triangulation contains $O(|Q|+k)$
simplices.

Assign distinct boundary edges of the $i$-th disk
to the marked points of $B_i$, respecting their
cyclic order with respect to the induced boundary
orientation of the complementary surface.
For each assigned edge $uv$, let $uvw$ be the
triangle incident to $uv$ on the disk side.
Introduce a new vertex $p$ in the interior of
$uvw$ and subdivide this triangle into the three
triangles
\[
uvp,\qquad vwp,\qquad wup.
\]
Replace the boundary edge $uv$ of the disk by
the path $upv$, thereby transferring the triangle
$uvp$ from the disk to its complement.
The new vertex $p$ represents the marked point
assigned to $uv$.

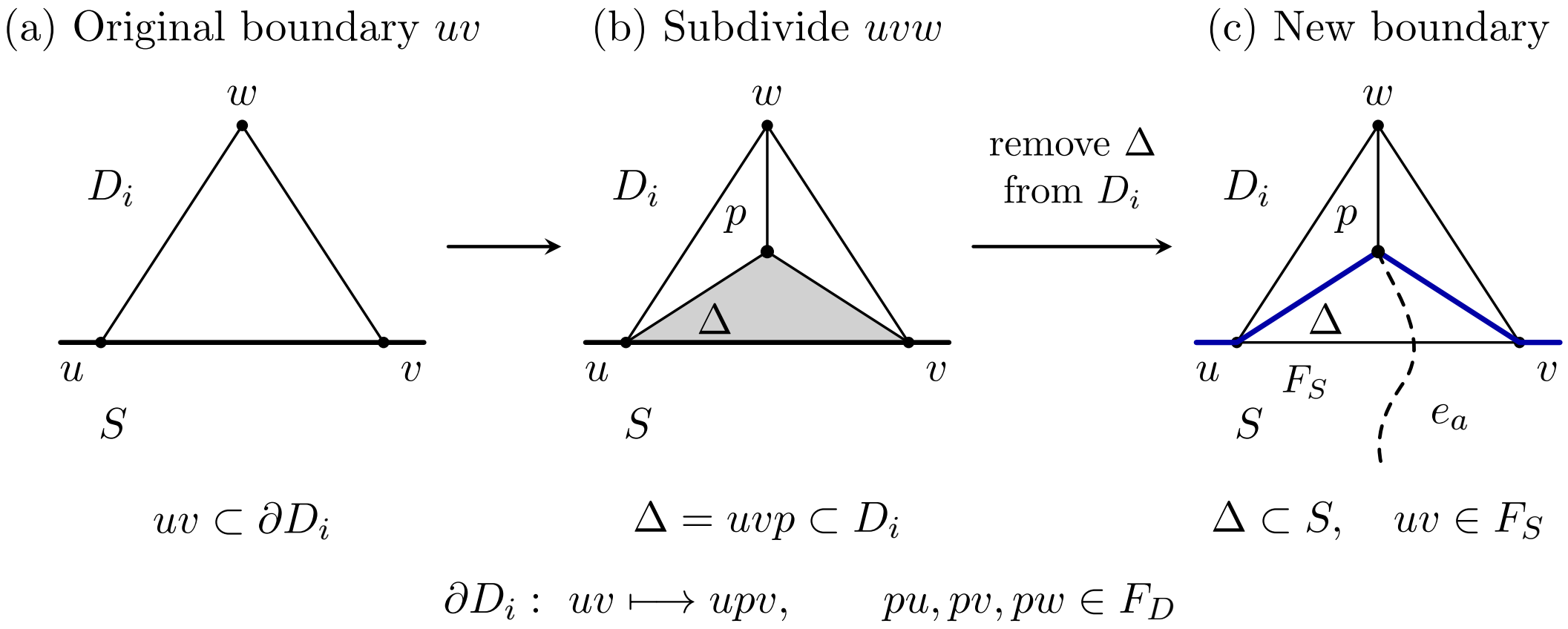
\begin{figure}
\centering
\begin{tikzpicture}[
  x=0.90cm,y=0.90cm,font=\small,>=stealth,
  line cap=round,line join=round,line width=0.65pt
]

\node at (0,3.10) {(a) Original boundary $uv$};
\node at (5.20,3.10) {(b) Subdivide $uvw$};
\node at (11.25,3.10) {(c) New boundary};

\begin{scope}[shift={(5.20,0)}]
\fill[black!18] (-1.40,0) -- (1.40,0) -- (0,0.90) -- cycle;
\end{scope}

\foreach \h in {0,5.20,11.25}{
\begin{scope}[shift={(\h,0)}]
  \draw (-1.40,0) -- (0,2.15) -- (1.40,0);
  \foreach \a/\b in {-1.40/0,1.40/0,0/2.15}{
    \fill (\a,\b) circle (1.45pt);
  }
  \node[below left] at (-1.40,-0.03) {$u$};
  \node[below right] at (1.40,-0.03) {$v$};
  \node[above] at (0,2.19) {$w$};
  \node at (-1.30,1.53) {$D_i$};
  \node at (-1.28,-0.80) {$S$};
\end{scope}
}

\foreach \h in {0,5.20}{
\begin{scope}[shift={(\h,0)}]
  \draw[line width=1.25pt] (-1.80,0) -- (1.80,0);
\end{scope}
}

\begin{scope}[shift={(5.20,0)}]
\draw (-1.40,0) -- (0,0.90) -- (1.40,0);
\draw (0,0.90) -- (0,2.15);
\fill (0,0.90) circle (1.70pt);
\node[above left] at (-0.04,0.92) {$p$};
\node at (-0.52,0.23) {$\Delta$};
\end{scope}

\begin{scope}[shift={(11.25,0)}]
\draw (-1.40,0) -- (1.40,0);
\draw (0,0.90) -- (0,2.15);
\draw[blue!65!black,line width=1.35pt]
  (-1.80,0) -- (-1.40,0) -- (0,0.90)
  -- (1.40,0) -- (1.80,0);
\node at (-0.52,0.23) {$\Delta$};
\node[below,font=\footnotesize] at (-0.72,-0.06) {$F_S$};

\begin{scope}
  \clip (-1.80,-1.24) rectangle (1.80,2.60);
  \draw[dashed,line width=0.90pt]
    (0,0.90) .. controls (0.10,0.60) and (0.56,0.05) .. (0.25,-0.40)
    .. controls (0.02,-0.73) and (-0.10,-1.08) .. (0.15,-1.48);
\end{scope}

\node[right] at (0.35,-0.74) {$e_a$};
\fill (0,0.90) circle (1.70pt);
\node[above left] at (-0.04,0.92) {$p$};
\end{scope}

\draw[->,line width=0.85pt] (2.04,0.95) -- (3.16,0.95);
\draw[->,line width=0.85pt] (7.24,0.95) -- (9.21,0.95);
\node[above,align=center,font=\footnotesize] at (8.225,1.16)
{remove $\Delta$\\from $D_i$};

\node at (0,-1.77) {$uv\subset\partial D_i$};
\node at (5.20,-1.77) {$\Delta=uvp\subset D_i$};
\node at (11.25,-1.77) {$\Delta\subset S,\quad uv\in F_S$};
\node at (5.625,-2.57)
{$\partial D_i:\ uv\longmapsto upv,
  \qquad pu,pv,pw\in F_D$};

\end{tikzpicture}
\caption{Local modification of the capping disk $D_i$.
Insert an interior vertex $p$ into the triangle $uvw$ and join it to $u,v,w$. 
Transferring $\Delta=uvp$ from $D_i$ to $S$ replaces the
boundary edge $uv$ by the path $upv$, 
while $uv$ remains a triangulation edge in $F_S$.}
\label{fig:triangulation}
\end{figure}

Since distinct assigned edges belong to distinct
triangles on the disk side, these modifications
can be performed independently.
Each modification introduces only a constant
number of simplices.
Every marked vertex $p$ has degree three.
The edges $pu$ and $pv$ belong to the boundary
of the modified disk, while $pw$ lies in the disk.
Moreover, each of these edges joins $p$ to an
unmarked vertex.
Consequently, conditions~(3) and~(4) hold.

The modified disks remain pairwise disjoint,
and the closure of their complement is a compact
connected oriented surface of genus zero with
$k$ boundary components.
By construction, its marked boundary components
have the same cyclic orders of marked points
as those of $S$.
Hence there exists an orientation-preserving
homeomorphism from this surface to $S$ respecting
the boundary components and their marked points.

Identifying the modified disks with
$D_1,\ldots,D_k$ and their complementary surface
with $S$, we obtain the required triangulation
$T$ of $\widehat S$.
Conditions~(1)--(5) follow from the construction.

Let
\[
H_0=T^{(1)}
\]
be the $1$-skeleton of $T$.
Since $T$ is a simplicial triangulation of the
sphere, $H_0$ is a simple maximal planar graph
and is therefore $3$-connected.
By Whitney's uniqueness theorem
\cite{Whitney1933}, every embedding of $H_0$
in the sphere is equivalent to its prescribed
embedding under a homeomorphism of the sphere.

\medskip
\noindent
\textbf{Construction of the graph $H$.}
For every pair $a=\{p,q\}\in\mathcal{P}$,
introduce an edge $e_a$ joining $p$ and $q$.
Let $H$ be the graph obtained from $H_0$ by
adding all these edges.
We refer to the edges of $H_0$ as
\emph{triangulation edges} and to the newly
introduced edges as \emph{matching edges}.
Put
\[
F_0=E(H_0),
\qquad
F_{\mathcal{P}}=\{e_a\mid a\in\mathcal{P}\}.
\]
Thus,
\[
V(H)=V(H_0),
\qquad
E(H)=F_0\sqcup F_{\mathcal{P}}.
\]

\begin{figure}
\centering
\begin{tikzpicture}[
  x=0.95cm,y=0.95cm,font=\small,>=stealth,
  line cap=round,line join=round,
  sedge/.style={black,line width=0.45pt},
  dedge/.style={blue!65!black,line width=0.85pt},
  medge/.style={red!65!black,dashed,line width=0.95pt}
]
  \node at (4.40,4.60)
    {$a=\{p_1,p_3\},\quad b=\{p_2,p_4\},\quad
      \mathcal P=\{a,b\}$};
  \node at (0,3.75) {$H_0=T^{(1)}$};
  \node at (8.80,3.75) {$H$};

  \foreach \h in {0,8.80}{
    \begin{scope}[shift={(\h,0)}]
      \coordinate (u0) at (-0.60,0.90);
      \coordinate (u1) at (0.60,0.90);
      \coordinate (u2) at (2.00,-1.50);
      \coordinate (u3) at (-2.00,-1.50);
      \coordinate (w) at (0,-0.30);
      \coordinate (t) at (0,2.60);
      \coordinate (p1) at (0,0.55);
      \coordinate (p2) at (1.10,-0.30);
      \coordinate (p3) at (0,-1.17);
      \coordinate (p4) at (-1.10,-0.30);

      \draw[sedge] (u0) -- (u1) -- (u2) -- (u3) -- cycle;
      \foreach \u in {u0,u1,u2,u3}{\draw[sedge] (t) -- (\u);}

      \foreach \u in {u0,u1,u2,u3,p1,p2,p3,p4}{
        \draw[dedge] (w) -- (\u);
      }
      \draw[dedge]
        (u0) -- (p1) -- (u1) -- (p2) -- (u2)
        -- (p3) -- (u3) -- (p4) -- cycle;

      \ifdim\h pt>0pt
        
        \draw[medge]
          (p1) .. controls (0.12,1.02) and (0.50,1.45) .. (1.50,1.45)
          .. controls (2.80,1.50) and (3.05,0.10) .. (2.80,-0.90)
          .. controls (2.50,-2.15) and (0.40,-2.20) .. (p3);
        \draw[medge]
          (p4) .. controls (-2.50,-0.50) and (-2.65,1.90) .. (-1.60,2.85)
          .. controls (-0.50,3.65) and (1.85,3.20) .. (2.50,1.20)
          .. controls (2.90,0.20) and (1.80,-0.30) .. (p2);
        \node at (2.70,-1.65) {$e_a$};
        \node at (-2.05,2.75) {$e_b$};
      \fi

      \foreach \u in {u0,u1,u2,u3,w,t}{
        \fill (\u) circle (1.10pt);
      }
      \foreach \p in {p1,p2,p3,p4}{
        \fill (\p) circle (1.65pt);
      }
      \node[font=\footnotesize,inner sep=0pt] at (0.18,0.41) {$p_1$};
      \node[below,font=\footnotesize,inner sep=0pt] at (1.10,-0.48) {$p_2$};
      \node[left,font=\footnotesize,inner sep=0pt] at (-0.10,-1.01) {$p_3$};
      \node[below,font=\footnotesize,inner sep=0pt] at (-1.10,-0.48) {$p_4$};
      \node[font=\footnotesize,inner sep=0pt] at (-0.58,0.05) {$D_1$};
      \node at (0,-2.20) {$S$};
    \end{scope}
  }

  \draw[->,line width=0.85pt] (2.85,0.65) -- (5.60,0.65);
  \node[above,font=\footnotesize] at (4.225,0.93) {add $e_a,e_b$};
  \node[below,font=\footnotesize] at (4.225,0.37) {$V(H)=V(H_0)$};
  \node at (0,-2.85) {$E(H_0)=F_0=F_S\sqcup F_D$};
  \node at (8.80,-2.85) {$E(H)=F_0\sqcup F_{\mathcal P}$};

  \draw[sedge] (0.50,-3.65) -- (1.30,-3.65);
  \node[right] at (1.45,-3.65) {$F_S$};
  \draw[dedge] (3.65,-3.65) -- (4.45,-3.65);
  \node[right] at (4.60,-3.65) {$F_D$};
  \draw[medge] (6.80,-3.65) -- (7.60,-3.65);
  \node[right] at (7.75,-3.65) {$F_{\mathcal P}=\{e_a,e_b\}$};
\end{tikzpicture}
\caption{Construction of $H$ from $H_0=T^{(1)}$ by adding the matching edges $e_a$ and $e_b$. 
The sphere is displayed in the plane, 
with the point at infinity belonging to $S$.}

\label{fig:construction of graph H}
\end{figure}
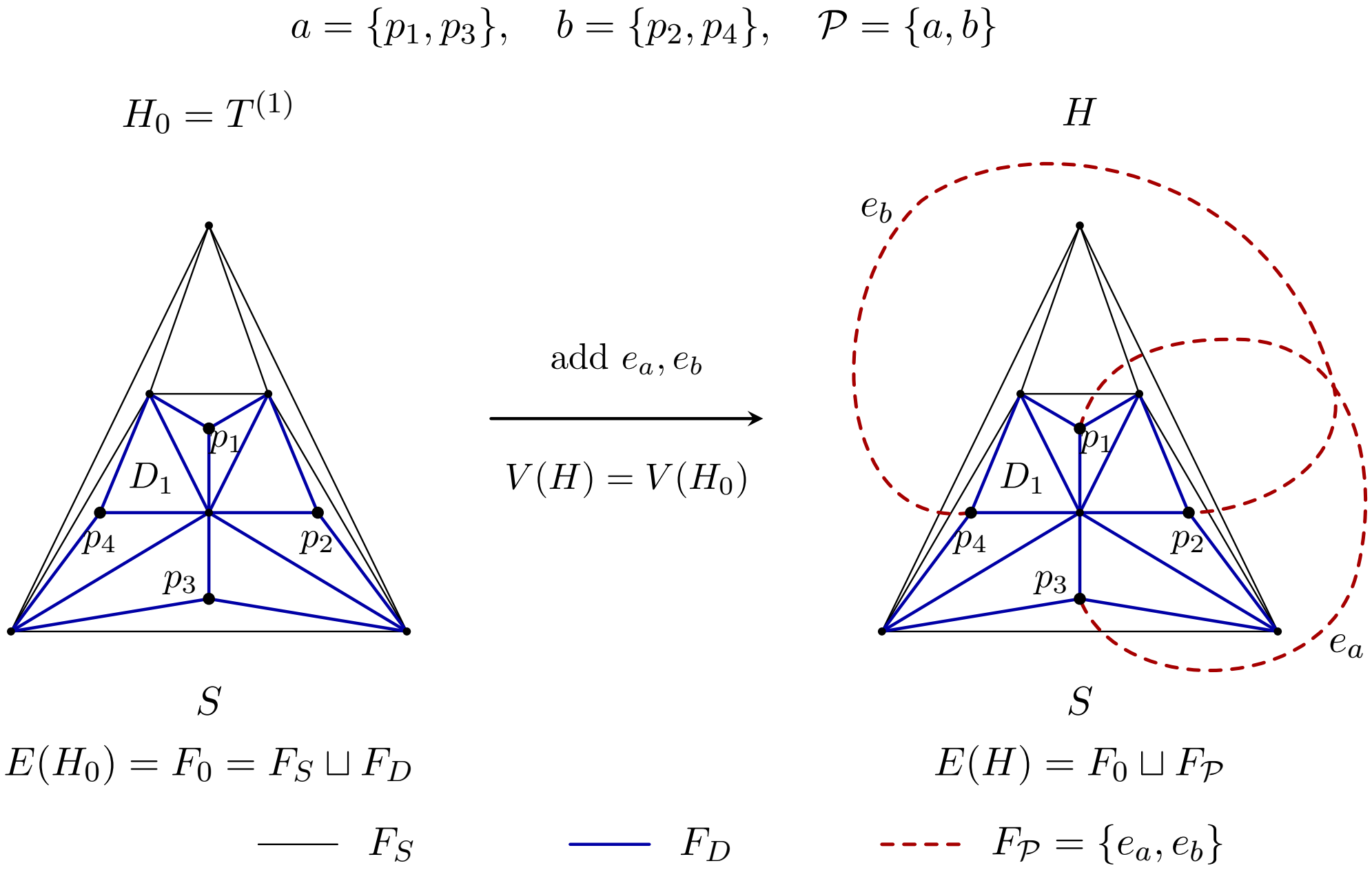

By condition~(3), no matching edge duplicates
a triangulation edge.
Furthermore, since $\mathcal{P}$ is a partition
of $Q$ into two-element subsets, distinct matching
edges have disjoint endpoint sets.
Consequently, $H$ is a simple graph.
Partition the set of triangulation edges as
\[
F_0=F_S\sqcup F_D,
\]
where $F_D$ consists of the edges contained in
the capping disks, including their boundary edges,
and $F_S$ consists of all remaining triangulation
edges.

Define the collection of permitted crossing pairs by
\begin{align*}
R_H={}&
\bigl\{
\{e_a,e_b\}\mid \{a,b\}\in R
\bigr\}\\
&\cup
\bigl\{
\{e,f\}\mid
e\in F_{\mathcal{P}},\ f\in F_S
\bigr\}.
\end{align*}
Thus, crossings between triangulation edges are
prohibited.
Matching edges may cross triangulation edges
in $F_S$, but not those in $F_D$.
Finally, crossings between two matching edges
$e_a$ and $e_b$ are permitted if and only if
$\{a,b\}\in R$.
Observe that no pair of adjacent edges of $H$
belongs to $R_H$.
Indeed, distinct matching edges have disjoint
endpoint sets, and condition~(4) ensures that
every triangulation edge sharing an endpoint
with a matching edge belongs to $F_D$.

\medskip
\noindent
\textbf{Correctness of the reduction.}
We show that $(\mathcal{P},R)$ admits a realization
on $S$ if and only if $(H,R_H)$ is weakly realizable
on the sphere.
Suppose first that
\[
\mathcal{A}=\{\alpha_a\mid a\in\mathcal{P}\}
\]
is a realization of $(\mathcal{P},R)$ on $S$.
Retain the prescribed embedding of $H_0$ in
$\widehat S$ and draw each matching edge $e_a$
along the corresponding arc $\alpha_a$.
By a sufficiently small perturbation of the arcs,
fixing their endpoints and preserving all required
disjointness conditions, we may assume that the
resulting drawing is in general position and
that the interiors of the matching edges avoid
all vertices of $H_0$.
Since the arcs are properly embedded in $S$,
their interiors are disjoint from the capping
disks.
In particular, no matching edge crosses an edge
of $F_D$.
Furthermore, since $\mathcal{A}$ is a realization
of $(\mathcal{P},R)$, two matching edges $e_a$
and $e_b$ can cross only if $\{a,b\}\in R$.
It follows that every crossing in the resulting
drawing of $H$ is permitted by $R_H$.
Hence $(H,R_H)$ is weakly realizable.

Conversely, suppose that $(H,R_H)$ admits a
weak realization on the sphere.
Since crossings between triangulation edges
are prohibited, the restriction of this drawing
to $H_0$ is an embedding of $H_0$.
By Whitney's uniqueness theorem, there exists
a homeomorphism of the sphere taking this
embedding to the prescribed embedding of $H_0$
in $\widehat S$.
Applying this homeomorphism to the entire drawing,
we may assume that the triangulation edges
coincide with the edges of $T$.

We claim that the interior of every matching
edge is contained in $\operatorname{int}(S)$.
Indeed, let $e_a$ be a matching edge.
Since every boundary edge of $S$ belongs to
$F_D$, the interior of $e_a$ cannot cross any
boundary edge.
Moreover, the interior of $e_a$ contains no
vertex of $H_0$.
By the general-position assumption, it follows
that the interior of $e_a$ is disjoint from
$\partial S$.
Since the interior of $e_a$ is connected, it
is contained either in $\operatorname{int}(S)$
or in $\operatorname{int}(D_i)$ for some
$i\in\{1,\ldots,k\}$.
Suppose that the latter holds.
Since all edges of the triangulation contained
in $D_i$ belong to $F_D$, the interior of $e_a$
is disjoint from the $1$-skeleton of the
triangulation of $D_i$.
Consequently, it is contained in the interior
of a single triangular face of $D_i$.
Both endpoints of $e_a$ must therefore belong
to the closure of this face.
Since these endpoints are distinct vertices
of $T$, they are adjacent in $T$.
This contradicts condition~(3), because both
endpoints are marked vertices.
Thus, the interior of every matching edge lies
in $\operatorname{int}(S)$, as claimed.

The matching edges therefore determine a
collection of properly embedded arcs on $S$
joining the prescribed pairs of marked points.
By the definition of $R_H$, two such arcs
corresponding to $a,b\in\mathcal{P}$ can
intersect only if $\{a,b\}\in R$.
Putting these arcs in general position, if
necessary, yields a realization of
$(\mathcal{P},R)$ on $S$.
This establishes the required equivalence.

\medskip
\noindent
\textbf{Complexity of the reduction.}
Put
\[
N=|Q|+k.
\]
By condition~(5), the triangulation $T$ contains
$O(N)$ simplices.
Since the number of matching edges is $|Q|/2$,
we have
\[
|V(H)|+|E(H)|=O(N).
\]
Furthermore,
\[
|R_H|
\leq\binom{|E(H)|}{2}
=O(N^2).
\]

All steps in the construction are combinatorial:
they involve subdivisions of simplices, insertion
of vertices and edges, and enumeration of
permitted crossing pairs.
In particular, no geometric coordinates or
explicit realization of the input arc system
are required.
The graph $H$ and the collection $R_H$ can
therefore be constructed in polynomial time
from the input data.
With vertices and edges represented by integer
indices, the resulting instance $(H,R_H)$ has
encoding length
\[
O(N^2\log(N+1)).
\]
Since weak realizability on the sphere is
equivalent to weak realizability in the plane,
the construction gives a polynomial-time reduction
from the arc realization problem to the planar
weak realizability problem.
The assertion now follows from
Theorem~\ref{th:weak-realizability-NP}.
\end{proof}

\subsection{Complexity of spherical equations}
\label{subsec:spherical-complexity}
\label{se:spherical-complexity}

We are now ready to establish the main complexity
result of the paper.

\begin{theorem}
\label{thm:uniform-spherical-NP}
\label{th:uniform-spherical-NP}
The uniform spherical Diophantine problem over
finitely generated partially commutative groups
belongs to $\NP$.
\end{theorem}

\begin{proof}
Let $\Gamma=(X,E)$ be a finite simplicial graph
and consider a spherical equation
\[
\mathcal{E}:\qquad
\prod_{j=1}^k z_j^{-1}c_jz_j=1
\]
over $G_\Gamma$.
Put
\[
L=\sum_{j=1}^k |c_j|.
\]
We may discard all empty coefficient words.
If no coefficients remain, the equation is
trivially solvable.
Thus, we may assume that $1\leq k\leq L$.

Let $S=S_{\mathcal{E}}$ be the associated marked
oriented surface of genus zero, and let $Q$
be its set of marked boundary points.
In particular, $|Q|=L$.
Nondeterministically choose a boundary matching
$\mathcal{P}$ of $Q$, that is, a partition of
$Q$ into two-element subsets satisfying
\[
\lambda(p)=\lambda(q)
\qquad\text{and}\qquad
\varepsilon(p)=-\varepsilon(q)
\]
for every $\{p,q\}\in\mathcal{P}$.
Define
\[
R=
\left\{
\{a,b\}\in\binom{\mathcal{P}}{2}
\mid
\{\lambda(a),\lambda(b)\}\in E
\right\}.
\]
Since the endpoints of every pair in $\mathcal{P}$
have identical generator labels and opposite
signs, every realization of $(\mathcal{P},R)$
on $S$ determines an admissible arc system:
assign to each arc the common generator label
of its endpoints and the unique coorientation
compatible with their signs.

Conversely, every admissible arc system on $S$
determines a boundary matching $\mathcal{P}$
and a realization of the corresponding
$(\mathcal{P},R)$.
By Theorem~\ref{th:no-annuli}, the equation
$\mathcal{E}$ admits a solution if and only if
there exists a boundary matching $\mathcal{P}$
for which $(\mathcal{P},R)$ admits a realization
on $S$.
By Lemma~\ref{lem:planar-arc-realization}, the
existence of such a realization can be certified
in polynomial time.

It remains to verify the complexity bound.
The boundary matching $\mathcal{P}$ can be
specified using $O(L\log(L+2))$ bits, and its
correctness can be checked in polynomial time.
The collection $R$ contains $O(L^2)$ pairs and
can be constructed in polynomial time by testing
adjacency of the corresponding generator labels
in $\Gamma$.
Since $k\leq L$, the instance of the arc realization
problem has size polynomial in $L$.
By Lemma~\ref{lem:planar-arc-realization}, this
instance admits a polynomial-time reduction to
the weak realizability problem.
Consequently, solvability of $\mathcal{E}$ can
be decided in nondeterministic polynomial time
in the combined encoding size of $\Gamma$
and $\mathcal{E}$.
\end{proof}

In particular, fixing the defining graph gives
the following immediate consequence.

\begin{corollary}
\label{thm:NP}
For every finite simplicial graph $\Gamma$,
the spherical Diophantine problem over $G_\Gamma$
belongs to $\NP$.
\end{corollary}

Combining Theorem~\ref{thm:uniform-spherical-NP}
with the results of Section~\ref{se:lower-bounds},
we obtain a complete complexity classification
of the spherical Diophantine problem over
finitely generated partially commutative groups.

\begin{theorem}
\label{cor:spherical-classification}
Let $\Gamma$ be a finite simplicial graph.
Then the following statements hold:
\begin{enumerate}
\item
If $\Gamma$ is complete, then the spherical
Diophantine problem over $G_\Gamma$ is solvable
in linear time.

\item
If $\Gamma$ is not complete, then the spherical
Diophantine problem over $G_\Gamma$ is $\NP$-complete.

\item
The uniform spherical Diophantine problem over
finitely generated partially commutative groups
is $\NP$-complete.
\end{enumerate}
\end{theorem}

\begin{proof}
The first assertion follows from
Proposition~\ref{pr:complete-Gamma}.

If $\Gamma$ is not complete, then
Theorem~\ref{th:spherical-NP-hardness}
establishes $\NP$-hardness of the spherical
Diophantine problem over $G_\Gamma$, while
Theorem~\ref{thm:uniform-spherical-NP}
establishes its membership in $\NP$.

Finally, $\NP$-hardness of the uniform problem
follows by restricting the defining graph to
a fixed graph consisting of two nonadjacent
vertices.
Membership in $\NP$ follows from
Theorem~\ref{thm:uniform-spherical-NP}.
\end{proof}

We emphasize that the proof of
Theorem~\ref{thm:uniform-spherical-NP}
requires neither a polynomial bound on the
lengths of solutions nor a polynomial bound
on the area of solution diagrams.
Instead, a certificate of solvability consists
of a matching of the boundary letter occurrences
and a certificate of weak realizability of
the associated graph.

The geometric characterization of
Theorem~\ref{th:no-annuli} applies to quadratic
equations of arbitrary genus.
However, the reduction in
Lemma~\ref{lem:planar-arc-realization}
uses the fact that capping the boundary components
of a surface of genus zero produces a sphere,
on which the embedding of the constructed
triangulation graph is unique up to homeomorphism.
Extending this approach to surfaces of positive
genus requires additional arguments and is left
for future work.

\bibliography{main_bibliography}

\end{document}